\IfFileExists{siamltex.cls}{%
  \documentclass[leqno]{siamltex}%
  \newcommand{\usingsiam}{1}%
}{%
  \documentclass[11pt,a4paper]{article}%
  \usepackage[margin=25mm]{geometry}%
  \usepackage{amsthm}%
  \newcommand{\usingsiam}{0}%
}
\usepackage{amsmath,amssymb}
\makeatletter
\@ifundefined{c@theorem}{\newtheorem{theorem}{Theorem}[section]}{}
\@ifundefined{c@proposition}{}{}
\@ifundefined{c@lemma}{\newtheorem{lemma}[theorem]{Lemma}}{}
\@ifundefined{c@corollary}{\newtheorem{corollary}[theorem]{Corollary}}{}
\@ifundefined{c@remark}{\newtheorem{remark}[theorem]{Remark}}{}
\@ifundefined{keywords}{%
  \newenvironment{keywords}{\par\noindent\textbf{Key words.} }{\par}%
  \newenvironment{AMS}{\par\noindent\textbf{AMS subject classifications.} }{\par}%
}{}
\makeatother

\newcommand{\spn}{\operatorname{span}}
\newcommand{\fl}[1]{\lfloor #1\rfloor}
\title{Sharp word-length bounds for distinguishing orthogonal systems by return amplitudes}
\author{M\'ario J. Pinheiro\thanks{Department of Physics, Instituto Superior T\'ecnico, Universidade de Lisboa, Lisbon, Portugal (\texttt{mpinheiro@tecnico.ulisboa.pt}).}}
\date{}
\ifnum\usingsiam=0 \makeatletter\renewcommand{\@fnsymbol}[1]{\ensuremath{*}}\makeatother\fi
\begin{document}
\maketitle
\thispagestyle{plain}
\begin{abstract}
How long can two orthogonal systems give identical return amplitudes before a word first distinguishes them? We allow each generator and its inverse at unit cost and measure the signed component along the initial unit vector. For a reference of cyclic dimension $m$, the largest finite distinguishing depth is $2m-1$. If its generators commute on the cyclic subspace, the largest depth is $2\fl{m/2}+1$. Neither bound depends on the dimension of the second system. The upper bounds follow from the Gram matrices of short orbits and, in the commuting case, interpolation on the joint spectrum. Two signed permutation constructions attain the bounds for every $m$. On a path the amplitude must reach an endpoint and retrace its steps. On a cycle it can return along either arc. For $L\ge2$ the least common dimension of a commuting and a noncommuting system that first disagree at length $L$ is $2\fl{L/2}$.
\end{abstract}

\section{The identification problem}
Reading Hopcroft's account of Turing machines \cite{hopcroft} led me to a question about the experiments from which a machine might learn a physical law. Suppose it has learnt that two operations can be interchanged. What experiment would tell it that this apparent freedom to change their order is an accident of how little it has seen?

My interest in this question comes from the mechanics of cyclic motion. A system can return to its initial shape and still have changed its orientation. If we record only the shape, we can repeat the cycle indefinitely and miss the effect. But there is another possibility. The instrument may be perfectly capable of registering the change, provided we carry the sequence of operations far enough. I wanted to know whether one could put a precise bound on how far that is.

Place a unit amplitude at site zero of a four-site ring. Each of two operations, $A$ and $B$, advances it by one site. There is just one difference between them. On the passage from site one to site two, $B$ reverses the sign of the amplitude. Suppose we can measure only the amplitude at site zero. When can we tell that the two operations differ?

After four forward steps the amplitude is back at the starting point. The word $ABAA$ gives $-1$, whereas $AABA$ gives $1$. Moving $B$ by one place is enough. Could we have detected the difference sooner by allowing backward steps? To do so we would have had to cross the marked edge and return to zero. Even the shortest such trip takes four steps.

The example suggests a question about the information in a single matrix coefficient. Suppose a second system reproduces every return amplitude of a known reference through some length. How far must we go before we can conclude that the two systems will agree forever? The second system may have many more degrees of freedom than the first. The answer depends only on the dimension $m$ of the reference orbit span. In the worst case the first discrepancy occurs at step $2m-1$. To see why, imagine cutting the ring open and starting at one end of the resulting path. A sign change at the far end can take $m-1$ steps to reach and another $m-1$ to bring home. We show that this delay is optimal. Commuting reference generators impose a smaller upper bound for $m\ge3$, and the ring gives the extremal example in that case.

We count each generator and its inverse as one step. Agreement through length $L$ requires agreement on \emph{every} word of length at most $L$. An experimenter who knows which word to try may need only a single reading at that length.

\paragraph{Related questions.}
For two linear representations of dimensions $m$ and $n$, the usual reachable-space argument gives a test through length $m+n-1$ \cite{kiefer}. Here we can dispense with $n$. The reason is that return amplitudes give the inner products between states reached along different paths. Once these states span the reference orbit, one further step determines how each generator acts on the span.

A related literature asks when short products span the entire matrix algebra generated by a family \cite{paz,shitov}. For commuting matrices of size $n$ the algebra length is at most $n-1$ \cite{gm}. Our question concerns the orbit of a single vector. Inverse letters play a specific role. For one orthogonal generator the powers from $-r$ to $r$ already give $2r+1$ consecutive powers. For several commuting generators there need be no single generator that separates the joint eigenvalues. Lemma~\ref{radius} shows why the same radius still suffices.
\section{Return amplitudes and the main results}
Let $G$ be a finite set of letters. In a system $(U,x)$ each $a\in G$ acts by an orthogonal operator $U_a$ on a real Hilbert space, with $U_{a^{-1}}=U_a^{-1}$. Write words in chronological order, so $U_{uv}=U_vU_u$, and let the empty word act as the identity. Define
\[
 f_U(w)=\langle x,U_wx\rangle,\quad K_r(U)=\spn\{U_wx:|w|\le r\},
 \quad K(U)=\bigcup_{r\ge0}K_r(U).
\]
The spaces are nested. We assume that their union has finite dimension $m$, the cyclic dimension of the reference, and that $\|x\|=1$. The distinguishing depth $D(U,V)$ is the shortest length on which $f_U$ and $f_V$ differ, or $\infty$ if they agree everywhere. The second system has its own unit vector $y$ and may act on a space of any dimension, even infinite.

\begin{theorem}\label{gen}
Let $U$ have cyclic dimension $m$ and let $V$ be any orthogonal system. If $f_U=f_V$ through length $2m-1$, there is an orthogonal isomorphism $T:K(U)\to K(V)$ with $Tx=y$ and $TU_a=V_aT$ on $K(U)$. In particular $D(U,V)\le 2m-1$ whenever finite. For every $m\ge1$ equality is attained with two generators on each of two $m$-dimensional spaces.
\end{theorem}

\begin{theorem}\label{main}
Suppose the generators of $U$ commute on $K(U)$ and put $r=\fl{m/2}$. If $f_U=f_V$ through length $2r+1$, the orthogonal isomorphism of Theorem~\ref{gen} exists. In particular every finite distinguishing depth is at most $2r+1$. The bound is attained for every $m\ge1$.
\end{theorem}

The two bounds differ in just one respect. How far from $x$ must we go to find a spanning set for $K(U)$? In general, $m-1$ steps suffice. Indeed, as soon as $K_j(U)=K_{j+1}(U)$, the space $K_j(U)$ is invariant under every letter, so growth stops. For commuting generators we need at most $\fl{m/2}$ steps.
\begin{remark}[Reformulation]\label{pd}
If $U$ commutes on $K(U)$, then $f_U(w)=\sum_z \|x_z\|^2 z^{w}$, where $z$ runs over $m$ distinct joint eigenvalue tuples on a product of circles and $z^w$ is the product of the corresponding powers (Section~\ref{proof}). The function $f_V$ is positive definite on the free group generated by $G$ (Gelfand--Naimark--Segal), and conversely every real normalized positive-definite function arises this way. Theorem~\ref{main} then says that a real normalized positive-definite function on a free group that agrees on the ball of radius $2\fl{m/2}+1$ with a real-valued $m$-atomic mixture of characters of the abelian quotient is that mixture. For $|G|=1$ this is a statement about trigonometric moments of atomic measures on the circle \cite{grenander}. The reconstruction step is related to flat extensions of positive moment matrices \cite{flat}; here one extra layer of mixed inner products suffices because every transition preserves the norm.
\end{remark}

The theorem identifies only the cyclic restrictions. An orthogonal direct summand invisible from $y$ may carry arbitrary noncommuting generators, and no sequence from the designated preparation can detect it.

\section{Proofs of the upper bounds}\label{proof}
\begin{lemma}\label{radius}
If $U$ commutes on its cyclic subspace of dimension $m$, then $K_{\fl{m/2}}(U)=K(U)$.
\end{lemma}
\begin{proof}
Complexify the cyclic subspace. The commuting unitary restrictions are simultaneously diagonalizable. For each distinct joint eigenvalue tuple $z$, let $x_z$ be the corresponding projection of $x$. Every orbit vector in that eigenspace is a multiple of $x_z$. Cyclicity therefore gives exactly $m$ distinct tuples with nonzero projections, each spanning its joint eigenspace.

To recover $x_z$ we need a polynomial that singles out $z$ on the joint spectrum. The useful point is that we can eliminate two unwanted tuples at a time (see \cite{gasca} for background on multivariate interpolation). Map a tuple to the real vector of real and imaginary parts of its coordinates. All these points lie on the sphere of radius $\sqrt{|G|}$. Fix a target point. Pair the other $m-1$ points, leaving at most one singleton. The line through two distinct points of a sphere cannot contain a third point of the sphere. Thus for each pair there is a real affine function vanishing on the pair and equal to one at the target. For a singleton the same separation is immediate. Their product equals the indicator of the target on this finite set and has degree at most $\lceil(m-1)/2\rceil=\fl{m/2}$.

On each circle the coordinates are $(z_j+z_j^{-1})/2$ and $(z_j-z_j^{-1})/(2i)$. Hence the product is a linear combination of Laurent monomials of total absolute degree at most $\fl{m/2}$. Each monomial is realized by a word within that length. Applying the polynomial to $x$ gives $x_z$ in the complexified short orbit span. These vectors span the complexification, so the real spans also agree.
\end{proof}

\paragraph{Proof of the upper bounds in Theorems~\ref{gen} and~\ref{main}.}
Choose $\rho$ so that $K_\rho(U)=K(U)$ and assume agreement through length $2\rho+1$. We may take $\rho=m-1$ in general and $\rho=\fl{m/2}$ in the commuting case. For $|u|,|v|\le\rho$ we have
\[
 \langle U_ux,U_vx\rangle=f_U(vu^{-1})
 =f_V(vu^{-1})=\langle V_uy,V_vy\rangle .
\]
Thus the two short orbits have the same Gram matrix. Any linear relation among the vectors $U_ux$ holds among the corresponding $V_uy$, since the squared norms of the two linear combinations agree. The assignment $U_ux\mapsto V_uy$ therefore extends to an isometry $T$ of $K(U)$ onto $W=K_\rho(V)$. The empty word gives $Tx=y$.

It remains to show that a step in the second system cannot take us out of $W$.
With one extra letter, $f_U(vau^{-1})=f_V(vau^{-1})$ for $|u|,|v|\le\rho$ gives
\[
 P_W V_a Tz=T U_a z\qquad (z\in K(U)),
\]
where $P_W$ is orthogonal projection and we used that $U_az\in K(U)$. Both $V_aTz$ and $TU_az$ have norm $\|z\|$, and $TU_az$ is the projection of $V_aTz$, so the perpendicular component vanishes. Thus $V_a$ maps $W$ into $W$ for each letter, in particular for inverse letters. Hence $W$ is invariant under all letters and contains $y$, so $W=K(V)$.\hfill\rule{1.15ex}{1.15ex}

\section{Two extremal constructions}
\subsection{The path. Sharpness of Theorem~\ref{gen}}\label{path}
Let the sites form a path with $m$ vertices. Unlike the ring in the introduction, this path gives the amplitude only one way back.

Number the sites $0,\ldots,m-1$ and start at $e_0$. Colour the edge from $i$ to $i+1$ by $A$ for even $i$ and by $B$ for odd $i$. In the reference system each letter swaps the two basis vectors on each edge of its colour and fixes all unmatched vectors. These are orthogonal involutions. The orbit contains every basis vector, so its span has dimension $m$.

At the last site there is a letter $C$ that fixes $e_{m-1}$. Choose either letter if $m=1$. In the second system change just this action to
\[
  C e_{m-1}=-e_{m-1}.
\]
The modified letter is still an orthogonal involution. Thus the availability of inverses introduces no additional moves.

Since the systems visit the same sites, their return amplitudes differ only if the path reaches the last site, applies $C$ there an odd number of times, and returns to zero. This requires at least
\[
 (m-1)+1+(m-1)=2m-1
\]
steps. Let $p$ be the word that follows the path from zero to the last site. In chronological order $pCp^{-1}$ attains the bound, with readings $+1$ and $-1$.

Both systems are cyclic. For $m\ge3$ the reference generators fail to commute, as one sees by applying $AB$ and $BA$ to $e_0$. For $m=1,2$ the reference commutes and the two bounds coincide.

For instance, on four sites $A$ exchanges $0$ with $1$ and $2$ with $3$, while $B$ exchanges $1$ with $2$. Changing the sign at site $3$ under $B$ first becomes visible in $ABABABA$. With the same four sites arranged in a ring, the maximum depth for a commuting reference is five.

\subsection{The cycle. Sharpness of Theorem~\ref{main} and minimum dimension}
Fix $L\ge2$, put $k=\fl{L/2}$, $d=2k$, and index the standard basis modulo $d$. Set $S e_j=e_{j+1}$ and $D_j=I-2e_je_j^\top$. In both systems take $x=y=e_0$ and $A=S$. The table gives the two choices of $B$ and the words $w,u$ that distinguish the order of the operations. Neither word uses an inverse.
\[
\begin{array}{c|cc|cc}
 L&B_0&B_1&w&u\\ \hline
 2k+1&I&D_k&A^kBA^k&BA^{2k}\\
 2k&S&SD_{k-1}&A^{k-1}BA^k&A^kBA^{k-1}
\end{array}
\]
The reference commutes, whereas $SD_jS^{-1}=D_{j+1}\ne D_j$ implies noncommutation in the second system. Both are cyclic because $S$ visits all sites.

\begin{lemma}\label{cycle}
The first disagreement has length $L$. At that length $f_0(w)=f_0(u)=f_1(u)=1$ and $f_1(w)=-1$.
\end{lemma}
\begin{proof}
Both systems visit identical sites. A difference requires a return to zero with an odd number of sign changes. For odd $L$, a change requires a $B$ or $B^{-1}$ at site $k$. Reaching the site and returning each cost at least $k$. For even $L$, a change requires crossing from $k-1$ to $k$ under $B$, or the reverse under $B^{-1}$. The distances of those endpoints from zero are $k-1$ and $k$. Including the crossing costs at least $2k$ in either direction. The displayed words make one full circuit, and only $w$ activates the sign change. This also covers $k=1$.
\end{proof}
\paragraph{Sharpness for every $m$.}
For even $m=2k$ take $L=2k+1$. For odd $m=2k+1\ge3$, use a cycle of size $2k+1$ and the same odd-case reflection at distance $k$. The lower bound is unchanged and $A^kB(A^{-1})^k$ returns with opposite signs, so the first disagreement is at length $2k+1=2\fl{m/2}+1$. For $m=1$ compare the scalars $1$ and $-1$. This completes Theorem~\ref{main}.

\begin{corollary}\label{cor}
Let the reference commute on its cyclic subspace and let both systems act on spaces of the same dimension $d$. If $D=L\ge2$ and the second system is noncommuting, then $d\ge2\fl{L/2}$, and this value is attained by the systems above, which commute, respectively fail to commute, on the whole space.
\end{corollary}
\begin{proof}
Put $k=\fl{L/2}$. A dimension below $2k$ gives $m\le d\le 2k-1$, hence $D\le 2\fl{m/2}+1\le 2k-1<L$ by Theorem~\ref{main}, a contradiction. Lemma~\ref{cycle} attains $d=2k$.
\end{proof}
Without commutativity the same argument with Theorem~\ref{gen} only gives $d\ge\lceil (L+1)/2\rceil$.

\section{What the measurement reveals}
Return to the four-site ring of the introduction. Here $B=SD_1$. The sign changes on the second step of $ABAA$, but the observer at site zero has to wait two more steps to see it.
\[
\begin{array}{c|ccccc|r}
 &0&1&2&3&4&f_1\\\hline
 ABAA&e_0&e_1&-e_2&-e_3&-e_0&-1\\
 AABA&e_0&e_1&e_2&e_3&e_0&1
\end{array}
\]
Shorter permutations yield equal readings in the second system, since its outputs then agree with a commuting system. The first detectable order effect therefore has depth exactly $L$ in these examples.

What if the detector reports intensity? The two systems occupy the same site after every word and differ at most by a sign. Squaring the return amplitude therefore makes them indistinguishable at every length. Changing the preparation can have the opposite effect. In the odd construction, moving both preparation and readout to $e_k$ exposes the difference in a single application of $B$.

One physical interpretation uses identical ideal oscillators. Acting on both quadratures by $(q,p)\mapsto(U_aq,U_ap)$ preserves the standard symplectic form and the energy $(\|q\|^2+\|p\|^2)/2$. The dimension in Corollary~\ref{cor} counts real amplitude coordinates before this doubling. A signed quadrature measurement requires a phase reference. The step count alone says nothing about the time needed to implement a control.
\paragraph{Choosing an experiment.}
One application I had in mind was the design of a test for a model inferred from short control sequences. Suppose, for example, that a commuting model of four coupled modes has cyclic dimension four. If the measured signed returns agree with its predictions through length four, there is still a reason to run a five-step experiment. In the odd construction with $k=2$, the words $AABAA$ and $BAAAA$ give opposite returns in the second system. The model predicts $+1$ for both. One of these readings can therefore refute the model. Certifying agreement requires more work. Under the hypotheses of Theorem~\ref{main}, agreement on \emph{all} words through length five settles the question for every longer sequence.

A related question arose in my work with time series. A record of the opening, highest, lowest and closing prices over an interval can leave us unable to tell which extreme came first. If the original observations are available, one can ask whether retaining that order improves predictions on later data. Here the distinction between the two experiments is important. In the ring we can deliberately interchange operations and repeat the measurement. In a price record we observe a single history. Any predictive value of the discarded order has to be established separately.

\section{Computational checks and further questions}
\paragraph{Exact checks.}
A breadth-first search on pairs of signed sites (four letters including inverses, unit cost per edge) shows that for every $L=2,\ldots,500$ the first unequal reading occurs at $L$ and the positive words in the table give the stated amplitudes. For each $m=1,\ldots,500$ separate searches gave first disagreement at $2m-1$ on the path and $2\fl{m/2}+1$ in the commuting examples. On the path each generator is its own inverse, so only two transitions per state need to be examined.

\paragraph{Numerical checks beyond the examples.}
We also tested the orbit bound on 126 commuting families with one to three generators in ambient dimensions 2 through 15. The rotation angles were random, sampled on a lattice, or chosen in arithmetic progression. We used the computed cyclic dimension in each case, since repeated spectral points can reduce it. The radius $\fl{m/2}$ always sufficed. In 55 cases reducing it by one lost part of the span.

Can a larger system fit the short data and still disagree later? For a three-dimensional reference consisting of two planar rotations with a common fixed axis, we fitted six-dimensional systems from 12 initial guesses. All 12 fits matched through length two to within $10^{-7}$. Over words of length at most four, the largest discrepancy in each run ranged from $0.60$ to $1.06$. When the fit included length three, the largest discrepancy through length five rounded to zero at four decimal places in all 12 runs. For the particular planar reference tested in dimension two, even a fit through length two gave no visible discrepancy through length four at this precision. These searches illustrate how the worst case can differ from a particular experiment.

\paragraph{Stability.}
The proof gives a uniform radius, yet a particular joint spectrum may allow much shorter tests. Which configurations require the full radius? The distinction matters especially when measurements are noisy. Two spectral points can lie very close together, and a polynomial that separates them exactly may have large coefficients. A stability estimate would have to account for the conditioning of the short orbit as well as the errors in the return amplitudes.

\end{document}